\documentclass[fleqn,final]{zzz}

\usepackage{amsmath,amsfonts,amsthm,mathrsfs,amssymb,verbatim,amscd,cite}
\usepackage[left=3.5cm,right=3.5cm,top=3.5cm,bottom=3.5cm]{geometry}
\usepackage{graphicx,epsfig}
\usepackage[pdftex]{hyperref}

\usepackage[T1]{fontenc}
\usepackage{lmodern}

\newcommand{\dd}{\,\mathrm{d}}
\newcommand{\expe}{\,\mathrm{e}}
\newcommand{\DLMF}[2]{\cite[\href{https://dlmf.nist.gov/#1}{#2}]{NIST:DLMF}}

\hypersetup{
  colorlinks=true,
  urlcolor=blue,
  linkcolor=red,
  citecolor=green
}

\newcommand{\beq}{\begin{equation}}
\newcommand{\ee}{\end{equation}}
\newcommand{\bea}{\begin{eqnarray}}
\newcommand{\eea}{\end{eqnarray}}

\begin{document}

\renewcommand{\PaperNumber}{***}
\FirstPageHeading

\ShortArticleName{Decreasing Second Logarithmic Derivatives and Complete Monotonicity for Legendre Functions}

\ArticleName{Decreasing Second Logarithmic Derivatives and Complete Monotonicity for Legendre Functions}

\Author{Howard S. Cohl\,$^\ast\orcidA{}$ and Varchas Y. Hebbale$^\dag\orcidB{}$}
\AuthorNameForHeading{H.~S.~Cohl, V.~Y.~Hebbale}

\Address{$^\ast$~Applied and Computational Mathematics Division,
National Institute of Standards and Technology,
Gaithersburg, Maryland, 20899-8910, U.S.A.} 
\EmailD{howard.cohl@nist.gov}

\Address{$^\dag$~Alliance Academy for Innovation, Cumming, Georgia,  30040, U.S.A.}

\EmailD{varchasayya@gmail.com}


\Abstract{For the Legendre function of the first kind $P_\nu$ with real $\nu>0$, we prove that its positive second logarithmic derivative with respect to $x$, where $z=\cosh x$, namely $(z^2-1)(P_\nu'/P_\nu)'+zP_\nu'/P_\nu$, is strictly decreasing on $z>1$. The proof combines a classical integral representation with an integrating-factor identity derived from the Legendre equation. We also obtain a sharp right-sided Liouville--Weyl fractional extension of this second logarithmic derivative through orders $0\le\alpha\le1$, with both signs occurring at every higher order. A product inequality follows; at degree $1/2$ the result describes the perimeter of an ellipse under area-preserving deformation. For the Legendre function of the second kind $Q_\nu$, writing $z=\cosh x$, we prove that $(-1)^k\frac{\mathrm d^k}{\mathrm dx^k}\log Q_\nu(\cosh x)>0$ for every $k\ge1$, $x>0$, and $\nu>-1$. This stronger hierarchy is a Legendre specialization of established hypergeometric coefficient and ratio theory. A positive linear combination of Legendre solutions shows that the common differential equation alone does not force this decrease of the second logarithmic derivative.}

\section{Introduction}\label{sec:intro}

The central question of this paper is how far logarithmic
convexity can be strengthened for the Legendre functions of
order zero. A positive second logarithmic derivative describes
an increasing relative rate of change, but does not determine
whether that increase becomes more or less pronounced.
Strict decrease of the second logarithmic derivative supplies this
additional information. A further question is whether these derivative
signs belong to a hierarchy extending to every order.
We investigate both questions in the hyperbolic coordinate
$z=\cosh x$, keeping the degree fixed and varying the argument.

A concrete motivation comes from the perimeter of an ellipse
under area-preserving deformation. The normalized perimeter
is represented by the Legendre function of the first kind with degree
$1/2$, with $x$ measuring the logarithm of the axis ratio.
In this setting, a positive and strictly decreasing second
logarithmic derivative means that
the relative rate of perimeter growth increases as the ellipse
becomes more elongated, while the rate of that increase
diminishes. We establish the corresponding derivative inequalities
for every real degree $\nu>0$ and derive a product
inequality, whose half-degree specialization compares
normalized ellipse perimeters.

The Legendre function of the second kind provides a complementary
perspective: its logarithmic derivatives satisfy a strict
alternating-sign hierarchy at every positive order.
The second logarithmic derivative with respect to $x$ of the
Legendre function of the first kind, by contrast, does not satisfy the corresponding
complete-monotonicity hierarchy.
A positive combination of Legendre solutions also shows that
the common differential equation alone does not force
a strictly decreasing second logarithmic derivative. The aim is therefore not
only to establish derivative inequalities, but also to identify
the solution-specific features that explain them, including
endpoint behavior and the integral or series representations
used in their proofs.

\subsection{The hyperbolic coordinate and second logarithmic derivatives}

We write $P_\nu$ and $Q_\nu$ for the Legendre functions of the first
and second kinds, respectively, of degree $\nu$ and order zero
\DLMF{14.1}{\S14.1}.
We study the second derivative of $\log P_\nu(\cosh x)$ with
respect to $x$ for real $\nu>0$ in the hyperbolic coordinate
$z=\cosh x$, with $z>1$.
The question is whether that derivative is positive and strictly
decreases as $x>0$ increases. This concerns variation in the
argument at fixed degree, rather than convexity in the degree.

The coordinate comes from the Legendre equation
\DLMF{14.2.E1}{(14.2.1)}:
\begin{equation}\label{eq:ode}
\bigl((z^2-1)y'(z)\bigr)'=\nu(\nu+1)y(z),
\end{equation}
where $z>1$.
Integrating the reciprocal square root of its leading coefficient
gives the independent-variable part of the Liouville transformation
\DLMF{1.13.E30}{(1.13.30)}:
\begin{equation}\label{eq:coordinate}
x:=\int_1^z\frac{\dd t}{\sqrt{t^2-1}}
=\operatorname{arcosh}z,\qquad z=\cosh x.
\end{equation}
The full transformation also rescales the dependent variable
(Section~\ref{sec:SL}); here we use only the coordinate.
This expresses the second logarithmic derivative in $x$ through
derivatives in $z$, as made explicit below.
The geometric interpretation and its rescaled ellipse parameter are
given in Section~\ref{sec:ellipse}.

\subsection{Main results}

To state the result directly in the original argument $z$, define
\begin{equation}\label{eq:Cdef}
C_\nu(z):=(z^2-1)\left(\frac{P_\nu'(z)}{P_\nu(z)}\right)'
+z\frac{P_\nu'(z)}{P_\nu(z)},
\end{equation}
where $z>1$.
Primes on $C_\nu$ mean derivatives in its argument. The chain rule gives,
for $x>0$,
\begin{equation}\label{eq:introchain}
\begin{aligned}
&\frac{\mathrm d^2}{\mathrm dx^2}\log P_\nu(\cosh x)=C_\nu(\cosh x),\\
&\frac{\mathrm d^3}{\mathrm dx^3}\log P_\nu(\cosh x)=\sinh x\,C_\nu'(\cosh x).
\end{aligned}
\end{equation}
Thus $C_\nu$ represents the second logarithmic derivative in the
natural coordinate $x$.
Theorem~\ref{thm:P} proves, for every real $\nu>0$,
\begin{equation}\label{eq:question}
C_\nu(z)>0,\qquad C_\nu'(z)<0,
\end{equation}
where $z>1$.
Equivalently, the logarithm has positive second derivative and
negative third derivative for $x>0$. Positivity alone does not
imply this decrease: the convex even function $x^2+x^4$ illustrates
the distinction. Positivity follows from the convexity criterion of
Anderson, Vamanamurthy and Vuorinen~\cite[Theorem~3.1(5)]{AVV2007},
as explained after Lemma~\ref{lem:Ppositive}; its strict decrease
requires the further argument here. The proof gives the explicit integral identity
\eqref{eq:Pidentity}. Corollary~\ref{cor:product} then gives a
product inequality involving the four arguments
$\cosh(x+y)$, $\cosh(x-y)$, $\cosh x$, and $\cosh y$,
with equality exactly when $xy=0$;
at $\nu=1/2$ it compares normalized ellipse perimeters.

For the Legendre function of the second kind $Q_\nu$,
Theorem~\ref{thm:Q} establishes the stronger hierarchy
\begin{equation}\label{eq:introQ}
(-1)^k\frac{\mathrm d^k}{\mathrm dx^k}\log Q_\nu(\cosh x)>0,
\end{equation}
where $k\ge1$ is an integer, $x>0$, and $\nu>-1$.
This is a Legendre specialization of established hypergeometric
coefficient and ratio results, which cover the full range $\nu>-1$:
see \cite[Theorems~1.3 and 3.1]{BVV2011} and K\"ustner's theorem
\cite{Kustner2002}, as restated in
\cite[Example~2]{DyachenkoKarp2022}. Section~\ref{sec:Q} retains a
self-contained proof of strictness, convergence, and the analytic
logarithm.

We use the definitions in Chen and Qi
\cite[p.~2, (1.1)--(1.2)]{ChenQi2005}. A smooth function $h$ on
$(0,\infty)$ is completely monotone if $(-1)^jh^{(j)}\ge0$ for
every integer $j\ge0$. A positive smooth function is logarithmically
completely monotone if its logarithm has these signs for orders
$j\ge1$. In either definition, ``strictly'' means that every
specified inequality is strict. In particular, logarithmic complete
monotonicity imposes no order-zero sign on the logarithm.
For the classical theory and the Bernstein--Widder representation, see
Widder~\cite[Chapter~IV, \S12]{Widder1946}. Dubourdieu~\cite[p.~98]{Dubourdieu1940}
showed that every nonconstant completely monotone function on
$(0,\infty)$ is strictly completely monotone:
$(-1)^jh^{(j)}(x)>0$ for every integer $j\ge0$ and $x>0$.

Thus \eqref{eq:introQ} says that $Q_\nu(\cosh x)$ is strictly
logarithmically completely monotone in $x$.
The corresponding second derivative of the logarithm of the
Legendre function of the first kind is not completely monotone
in $x$, as its expansion at zero shows.

Theorem~\ref{thm:fractionalP} gives a sharp fractional interpolation of the
first-kind signs: for $f_\nu=(\log P_\nu(\cosh x))''$, the right-sided
Liouville--Weyl derivative $W^\alpha f_\nu$ is positive on $(0,\infty)$
exactly for $0\le\alpha\le1$; every higher order takes both signs.
The same approach applies to the Legendre function of the second kind
$Q_\nu$ after removing the affine part of its logarithm: the normalized
remainder has positive Weyl derivatives at every order $\alpha\ge0$
(Remark~\ref{rem:fractionalQ}).

\subsection{Why the two proofs differ}

The order-zero functions $P_\nu$ and $Q_\nu$ are independent
solutions of the same equation, but their different endpoint
behaviors lead to different proof methods. The function $P_\nu$ is regular at $z=1$,
with $P_\nu(1)=1$; $Q_\nu$ is logarithmically singular there
(see \eqref{eq:Qzero}).
A classical integral representation for the Legendre function
$P_\nu$, displayed in \eqref{eq:Pintegral}, gives strict convexity of
$x\mapsto\log P_\nu(\cosh x)$ after the angular substitution
\eqref{eq:angular}. To prove
$C_\nu'<0$, we use the Riccati equation for $P_\nu'/P_\nu$
to derive a first-order identity for $C_\nu'$. Its integrating
factor and the regular endpoint turn positivity into the desired sign.

For $Q_\nu$, we write $Q_\nu(\cosh x)$ as an exponential factor
times a hypergeometric function. The logarithm of the remaining factor has positive power
series coefficients in $\expe^{-2x}$. Each term is a positive decaying
exponential, so all alternating derivatives have the required sign.
This explains why the result for the Legendre function of the
second kind extends to every derivative order, while the argument
for the Legendre function of the first kind does not.

Since both functions satisfy \eqref{eq:ode}, one might expect
the equation and positivity of a solution alone to force a strictly
decreasing second logarithmic derivative with respect to $x$.
Section~\ref{sec:SL} tests this possibility: for a positive degree-one
combination of the two solutions, that quantity has a positive
$z$-derivative at $z=2$.
The particular solution matters.

\subsection{Literature and organization}

Classical background includes the representations in
Section~\ref{sec:definitions} and the elliptic identities in Section~\ref{sec:ellipse}. Related inequality methods include Riccati bounds
\cite{Segura2012}, degree log-convexity for Legendre polynomials
\cite{Doslic2005}, and hypergeometric-ratio representations
\cite{DyachenkoKarp2022}. The $Q_\nu$ proof specializes Kaluza's sign criterion for reciprocal
power series \cite{Kaluza1928,BVV2011} and the classical
infinite-divisibility mechanism for positive logarithmic coefficients
\cite{Hansen1988}. K\"ustner's hypergeometric-ratio theorem
\cite{Kustner2002}, as restated in \cite[Example~2]{DyachenkoKarp2022},
also implies the full hierarchy (Remark~\ref{rem:Kustner}).
We distinguish these classical positivity, coefficient, and
moment-representation mechanisms from the identity
\eqref{eq:Pidentity} and the theorem on decreasing second logarithmic
derivatives proved here, and develop their Legendre product, perimeter,
and fractional-calculus consequences. The comparisons in
Section~\ref{sec:literature} establish these dependencies; they do not
establish earliest historical priority for every resulting formulation.

Section~\ref{sec:definitions} fixes the classical definitions and
branches. Sections~\ref{sec:P} and \ref{sec:Q} prove the two integer-order results.
Section~\ref{sec:fractional} gives their fractional-order extension.
Section~\ref{sec:consequences} develops the product and ellipse
consequences and explains the obstruction to complete monotonicity
of the second logarithmic derivative of the Legendre function of
the first kind.
Section~\ref{sec:SL} explains the role of the selected solution;
Section~\ref{sec:literature} separates the established comparisons
from open questions about literature and wider scope.

\section{Legendre functions and integral representations}\label{sec:definitions}

Write the shifted factorial as $(a)_0:=1$, $(a)_n:=a(a+1)\cdots(a+n-1)$ for $n\ge1$.
The Gauss hypergeometric function is defined by \DLMF{15.2.E1}{(15.2.1)}:
\begin{equation}\label{eq:hyperdef}
{}_2F_1(a,b;c;z):=\sum_{n=0}^\infty
\frac{(a)_n(b)_n}{(c)_n}\frac{z^n}{n!},
\end{equation}
where $c\notin\{0,-1,-2,\ldots\}$ and $|z|<1$ for the nonterminating
series, with analytic continuation where needed. If $a$ or $b$ is a
nonpositive integer, the series terminates and defines a polynomial for
all $z$. The formula \DLMF{15.2.E2}{(15.2.2)} also adopts the regularized hypergeometric function $\mathbf F={}_2F_1/\Gamma(c)$. Every ${}_2F_1$ below is ordinary.

For real $\nu$ and $z>1$, the order-zero specialization of
\DLMF{14.3.E6}{(14.3.6)} gives the Legendre function of the
first kind in our notation:
\begin{equation}\label{eq:Pdef}
P_\nu(z):={}_2F_1\left(-\nu,\nu+1;1;\frac{1-z}{2}\right),
\end{equation}
continued from $z=1$ along the positive real axis. It is the solution of \eqref{eq:ode}
that is analytic at $1$ and satisfies $P_\nu(1)=1$. For a nonnegative integer $\nu=N$,
\eqref{eq:Pdef} terminates and is the Legendre polynomial $P_N$.
The theorem below concerns $\nu>0$.

For $\nu>-1$ and $z>1$, the order-zero specialization of
\DLMF{14.3.E7}{(14.3.7)} gives the Legendre function of the
second kind in our normalization:
\begin{equation}\label{eq:Qdef}
Q_\nu(z):=\frac{\sqrt\pi\,\Gamma(\nu+1)}
{(2z)^{\nu+1}\Gamma(\nu+3/2)}
{}_2F_1\left(\frac{\nu+1}{2},\frac{\nu+2}{2};
\nu+\frac32;z^{-2}\right).
\end{equation}
Here $z^{-2}\in(0,1)$, so the defining series converges.
These Legendre functions on $z>1$ are
distinct from the Ferrers functions on $(-1,1)$. We restrict the principal complex branches
to the real interval $z>1$; square roots and powers of positive
quantities have their positive real values. Real logarithms are used
after positivity is established. The branch conventions are those of
\DLMF{14.21.i}{\S14.21(i)}.

A classical integral representation for the Legendre function $P_\nu$,
the case $m=0$ of \DLMF{14.12.E7}{(14.12.7)}, is
\begin{equation}\label{eq:Pintegral}
P_\nu(z)=\frac1\pi\int_0^\pi
\bigl(z+\sqrt{z^2-1}\cos\theta\bigr)^\nu\dd\theta,
\end{equation}
where $z>1$ and $\nu\in\mathbb R$. Its base is strictly positive.
A classical integral representation for the Legendre function of the
second kind, \DLMF{14.12.E6}{(14.12.6)}, is stated for Olver's
$\boldsymbol Q_\nu$. Converting by
$\boldsymbol Q_\nu=Q_\nu/\Gamma(\nu+1)$ at order zero
\DLMF{14.3.E10}{(14.3.10)} yields
\begin{equation}\label{eq:Qintegral}
Q_\nu(z)=\int_0^\infty
\bigl(z+\sqrt{z^2-1}\cosh u\bigr)^{-\nu-1}\dd u,
\end{equation}
where $z>1$ and $\nu>-1$.
The integral converges since its tail decays exponentially when
$\nu+1>0$. Thus $P_\nu,Q_\nu$ are positive on the respective domains.

\section{Decreasing second logarithmic derivative for \texorpdfstring{$P_\nu$}{Pnu}}\label{sec:P}

For $x>0$, put $z=\cosh x$. Then
$\mathrm dz/\mathrm dx=\sinh x=\sqrt{z^2-1}$ and
$\mathrm d^2z/\mathrm dx^2=z$. Direct differentiation gives
\begin{align}
&\frac{\mathrm d}{\mathrm dx}\log P_\nu(\cosh x)
=\sinh x\frac{P_\nu'(\cosh x)}{P_\nu(\cosh x)},\label{eq:chainfirst}\\
&\frac{\mathrm d^2}{\mathrm dx^2}\log P_\nu(\cosh x)
=C_\nu(\cosh x),\label{eq:chainsecond}\\
&\frac{\mathrm d^3}{\mathrm dx^3}\log P_\nu(\cosh x)
=\sinh x\,C_\nu'(\cosh x).\label{eq:chainthird}
\end{align}
Primes on $P_\nu$ and $C_\nu$ mean differentiation in their argument.
These identities verify \eqref{eq:introchain} directly. We first
establish $C_\nu>0$ independently of the assertion $C_\nu'<0$.

\begin{lemma}\label{lem:Ppositive}
For $\nu>0$, $\log P_\nu(\cosh x)$ is smooth and even on
$\mathbb R$, with strictly positive second derivative everywhere.
For $x>0$,
\[
0<\frac{\mathrm d}{\mathrm dx}\log P_\nu(\cosh x)<\nu.
\]
The upper constant is sharp: $\frac{\mathrm d}{\mathrm dx}\log P_\nu(\cosh x)\to\nu$ as
$x\to\infty$, so its supremum on $(0,\infty)$ is $\nu$,
never attained at a finite point. Consequently, for $z>1$,
\[
\frac{P_\nu'(z)}{P_\nu(z)}>0,\qquad C_\nu(z)>0.
\]
\end{lemma}
\begin{proof}
Writing the integration variable in \eqref{eq:Pintegral} as $\phi$,
the substitution $\phi=\pi-2\theta$ yields
\begin{equation}\label{eq:angular}
P_\nu(\cosh x)=\frac2\pi\int_0^{\pi/2}
\bigl(\expe^x\sin^2\theta+\expe^{-x}\cos^2\theta\bigr)^\nu\dd\theta.
\end{equation}
The substitution $\theta\mapsto\pi/2-\theta$ extends this identity to
all real $x$ and makes the right side even. On compact $x$-intervals
the positive base is bounded away from zero, which justifies
differentiation under the integral to any finite order.

For this integral calculation only, abbreviate the base by
$b:=\expe^x\sin^2\theta+\expe^{-x}\cos^2\theta$; subscripts $x$
denote partial derivatives. Then
\[
b_x=\expe^x\sin^2\theta-\expe^{-x}\cos^2\theta,\qquad b_{xx}=b,
\qquad bb_{xx}-b_x^2=4\sin^2\theta\cos^2\theta.
\]
Differentiation of \eqref{eq:angular}, followed by division by its
positive value, gives the ratio of ordinary integrals
\[
\frac{\mathrm d}{\mathrm dx}\log P_\nu(\cosh x)
=\nu\frac{\int_0^{\pi/2}b^{\nu-1}b_x\dd\theta}
{\int_0^{\pi/2}b^\nu\dd\theta}.
\]
Differentiating this ratio and using the displayed identity gives
\begin{eqnarray}
&&\hspace{-0.7cm}\frac{\mathrm d^2}{\mathrm dx^2}\log P_\nu(\cosh x)
\nonumber\\
&&\hspace{0.5cm}{}=4\nu\frac{\int_0^{\pi/2}b^{\nu-2}\sin^2\theta\cos^2\theta\dd\theta}
{\int_0^{\pi/2}b^\nu\dd\theta}+\nu^2\left[
\frac{\int_0^{\pi/2}b^{\nu-2}b_x^2\dd\theta}
{\int_0^{\pi/2}b^\nu\dd\theta}
-\left(\frac{\int_0^{\pi/2}b^{\nu-1}b_x\dd\theta}
{\int_0^{\pi/2}b^\nu\dd\theta}\right)^2\right]>0.\label{eq:integralconvexity}
\end{eqnarray}
Indeed, Cauchy--Schwarz applied to $b^{\nu/2}$ and
$b^{\nu/2-1}b_x$ gives
\[
\left(\int_0^{\pi/2}b^{\nu-1}b_x\dd\theta\right)^2
\le \left(\int_0^{\pi/2}b^\nu\dd\theta\right)
\left(\int_0^{\pi/2}b^{\nu-2}b_x^2\dd\theta\right).
\]
Thus the bracket in \eqref{eq:integralconvexity} is nonnegative.
The first term is strictly positive because its integrand is positive
for $0<\theta<\pi/2$ and $\nu>0$. This proves strict convexity of $\log P_\nu(\cosh x)$.
Evenness makes its first derivative zero at zero and positive for $x>0$.
Finally, $|b_x|<b$ on the angular interior makes the absolute value of
the first logarithmic derivative less than $\nu$.
Equations~\eqref{eq:chainfirst}--\eqref{eq:chainsecond} therefore
give the assertions in $z$.
For sharpness, \DLMF{14.8.E12}{(14.8.12)} gives, for every $\nu>0$,
\[
P_\nu(\cosh x)\sim
\frac{\Gamma(\nu+\tfrac12)}{\sqrt\pi\,\Gamma(\nu+1)}\expe^{\nu x}
,
\]
as $x\to\infty$. Thus $\log P_\nu(\cosh x)/x\to\nu$.
The derivative $\frac{\mathrm d}{\mathrm dx}\log P_\nu(\cosh x)$
is increasing and bounded by $\nu$; averaging it over $[0,x]$
shows that its limit is $\nu$.
\end{proof}

Lemma~\ref{lem:Ppositive} also follows from the convexity criterion
of Anderson, Vamanamurthy and Vuorinen
\cite[Lemma~1.1 and Theorem~3.1(5)]{AVV2007}. Indeed, Euler's integral
and transformation \DLMF{15.6.E1}{(15.6.1)}, \DLMF{15.8.E1}{(15.8.1)} give
\[
P_\nu(\cosh x)=\expe^{-(\nu+1)x}
{}_2F_1(\nu+1,\tfrac12;1;1-\expe^{-2x}),\qquad x\ge0.
\]
The positive-coefficient series has radius $R=1$, and the coefficient
sequence in their criterion is
$T_n=\nu+\tfrac12-\nu/(2(n+1))$, which is strictly increasing.
Their coefficient argument gives a pointwise positive second derivative;
evenness extends it to real $x$. Together with the endpoint argument
above, this yields the sharp first-derivative constant $\nu$ and
$C_\nu>0$. This application does not supply $C_\nu'<0$ or
\eqref{eq:Pidentity}; these are established below.

Horst Alzer observed the following application of
Lemma~\ref{lem:Ppositive}.
\begin{corollary}[Cyclic inequality]\label{cor:alzer}
For $\nu>0$ and $a,b,c\in\mathbb R$,
\[
\left[P_\nu(\cosh a)^{a-b}P_\nu(\cosh b)^{b-c}
P_\nu(\cosh c)^{c-a}\right]^{1/\nu}
\le \exp\bigl(a(a-b)+b(b-c)+c(c-a)\bigr).
\]
If $a,b,c\ge0$, there is also the lower bound
\[
1\le\left[P_\nu(\cosh a)^{a-b}P_\nu(\cosh b)^{b-c}
P_\nu(\cosh c)^{c-a}\right]^{1/\nu}.
\]
Equality in either bound holds if and only if $a=b=c$.
\end{corollary}
\begin{proof}
Alzer and Kwong~\cite[Lemma~2.3]{AlzerKwong2021} proved that, if $f$
is strictly increasing on an interval $J$, then
\[
0\le(a-b)f(a)+(b-c)f(b)+(c-a)f(c),
\]
where $a,b,c\in J$, with equality if and only if $a=b=c$.
By Lemma~\ref{lem:Ppositive},
\[
\frac{\mathrm d}{\mathrm dx}\bigl(\nu x-\log P_\nu(\cosh x)\bigr)
=\nu-\frac{\mathrm d}{\mathrm dx}\log P_\nu(\cosh x)>0,
\]
where $x\in\mathbb R$, by evenness and the bound in the lemma's proof.
Thus we may apply the cited inequality with
$f(x)=\nu x-\log P_\nu(\cosh x)$ on $\mathbb R$. Substitution gives
\begin{eqnarray*}
&&\hspace{-0.6cm}(a-b)\log P_\nu(\cosh a)+(b-c)\log P_\nu(\cosh b)
+(c-a)\log P_\nu(\cosh c)\\
&&\hspace{0.5cm}\le\nu\bigl[a(a-b)+b(b-c)+c(c-a)\bigr].
\end{eqnarray*}
Division by $\nu>0$ and exponentiation yield the stated inequality,
with the same equality condition. For the lower bound, apply the
same cyclic inequality to the strictly increasing function
$f(x)=\log P_\nu(\cosh x)$ on $[0,\infty)$.
\end{proof}

\begin{theorem}\label{thm:P}
For every real $\nu>0$ and $z>1$,
\begin{equation}\label{eq:Ptheorem}
C_\nu(z)>0,\qquad C_\nu'(z)<0.
\end{equation}
More precisely,
\begin{equation}\label{eq:Pidentity}
C_\nu'(z)
=\frac{-2}{(z^2-1)^2P_\nu(z)^2}
\int_1^z(t^2-1)P_\nu(t)^2 C_\nu(t)
\left(C_\nu(t)+2t\frac{P_\nu'(t)}{P_\nu(t)}+1\right)\dd t.
\end{equation}
Equivalently, $\log P_\nu(\cosh x)$ has positive second
derivative and negative third derivative for every $x>0$.
\end{theorem}
\begin{proof}
Lemma~\ref{lem:Ppositive} has established $C_\nu>0$ and
$P_\nu'/P_\nu>0$. It remains to prove $C_\nu'<0$. We derive a
first-order differential equation for $C_\nu'$ from the Riccati
equation, multiply by a positive integrating factor, and integrate
from the regular endpoint $z=1$. The resulting integral has a
strictly negative sign.

Fix $\nu>0$. For this calculation only, write
$u:=P_\nu'/P_\nu$, $d:=z^2-1$, and
$B:=C_\nu'=(du'+zu)'=du''+3zu'+u$.
Dividing \eqref{eq:ode} by $P_\nu>0$ gives
\begin{equation}\label{eq:Riccati}
d(u'+u^2)+2zu-\nu(\nu+1)=0.
\end{equation}
In particular,
\begin{align}
&C_\nu=du'+zu=\nu(\nu+1)-zu-du^2,\label{eq:curvaturealgebra}\\
&B=-u-2zu^2-(z+2du)u'.\label{eq:Balgebra}
\end{align}
Differentiate \eqref{eq:Riccati} and \eqref{eq:Balgebra}:
\begin{align}
&du''+(4z+2du)u'+2u+2zu^2=0,\label{eq:usecond}\\
&B'=-2u'-2u^2-8zuu'-2d(u')^2-(z+2du)u''.\label{eq:Braw}
\end{align}
Eliminating $u''$ gives the first-order differential identity
\begin{equation}\label{eq:B-identity}
dB'+(4z+2du)B=-2(du'+zu)(du'+3zu+1).
\end{equation}
For an explicit algebra check, the right side after elimination is
$-2\{du'+zu+d^2(u')^2+4zduu'+3z^2u^2\}$;
the expression in braces factors as $(du'+zu)(du'+3zu+1)$.

The positive integrating factor is $d^2P_\nu^2$, whose logarithmic
derivative is $4z/d+2u$. Hence \eqref{eq:B-identity} becomes
\begin{equation}\label{eq:IF}
(d^2P_\nu^2B)'=-2dP_\nu^2(du'+zu)(du'+3zu+1).
\end{equation}
Analyticity of $P_\nu$ at $1$ and $P_\nu(1)=1$ imply that
$u,u',u''$ and $B$ are bounded there. Thus $d^2P_\nu^2B\to0$
as $z\downarrow1$; the right side of \eqref{eq:IF} is ${\mathcal O}(z-1)$
and is integrable at that endpoint. Integrating from $1$ and
substituting back $u=P_\nu'/P_\nu$ and $d=z^2-1$ proves
\eqref{eq:Pidentity}.

Lemma~\ref{lem:Ppositive} makes $C_\nu(t)$ and
$1+2tP_\nu'(t)/P_\nu(t)$ strictly positive for $t>1$.
All remaining factors in the integral are positive, so
$C_\nu'(z)<0$ for every $z>1$.
Equations~\eqref{eq:chainsecond}--\eqref{eq:chainthird} prove the
hyperbolic formulation.
\end{proof}

Theorem~\ref{thm:P} also gives the sharp bounds
\[
0<C_\nu(z)<\frac{\nu(\nu+1)}2,\qquad \nu>0,\quad z>1.
\]
Regularity at $1$ gives $C_\nu(1+)=\nu(\nu+1)/2$.
Moreover $C_\nu(z)\to0$ as $z\to\infty$: otherwise its positive
decreasing limit, integrated in the $x$ coordinate, would contradict
the bounded first derivative in Lemma~\ref{lem:Ppositive}.
Both constants are therefore sharp and unattained on $z>1$.

\section{Logarithmic complete monotonicity for \texorpdfstring{$Q_\nu$}{Qnu}}\label{sec:Q}

The aim is to explain all alternating logarithmic derivatives of
the Legendre function of the second kind $Q_\nu$ at once. We first
factor it into an exponential and a hypergeometric function. If
the logarithm of that factor has positive coefficients in
$q=\expe^{-2x}$, its derivatives are sums of positive multiples of
$\expe^{-2nx}$ after the alternating signs are applied. The exponential
prefactor contributes only to the first derivative. The coefficient
lemma below supplies precisely these signs, together with convergence.

For the series argument, write $m:=\nu+1>0$ and
$q:=\expe^{-2x}$ for $x>0$. The hypergeometric factor will be used
throughout the coefficient calculation, so abbreviate it by
\begin{equation}\label{eq:Fm}
F_m(q):={}_2F_1(\tfrac12,m;m+\tfrac12;q).
\end{equation}
In \eqref{eq:Qintegral}, set $z=\cosh x$ and $w:=\tanh(u/2)$.
Then
\[
\cosh x+\sinh x\cosh u=\expe^{x}\frac{1-qw^2}{1-w^2},
\qquad \dd u=\frac{2\dd w}{1-w^2}.
\]
Changing next to $v:=w^2$ and applying Euler's integral
\DLMF{15.6.E1}{(15.6.1)}, converted from regularized to ordinary
${}_2F_1$, yields, since $m>0$,
\begin{equation}\label{eq:Qfactor}
Q_\nu(\cosh x)=\expe^{-mx}\int_0^1 v^{-1/2}(1-v)^{m-1}(1-qv)^{-m}\dd v
=\frac{\sqrt\pi\,\Gamma(m)}{\Gamma(m+\frac12)}\expe^{-mx}F_m(q).
\end{equation}
In particular,
\begin{equation}\label{eq:Fseries}
F_m(q)=\sum_{n=0}^\infty
\frac{(\frac12)_n(m)_n}{n!(m+\frac12)_n}q^n.
\end{equation}

Kaluza's sign criterion includes both the nonpositive reciprocal
nonconstant coefficients for log-convex positive series and the strict negative
nonconstant coefficients in the strictly log-convex case
\cite[Satz~3 and pp.~163--164]{Kaluza1928}; compare
Baricz, Vesti and Vuorinen \cite[Theorem~1.3]{BVV2011}.
Their Theorem~3.1 applies when $a,b,c>0$,
$2ab(c+1)\le(a+1)(b+1)c$, and $c\ge a+b-1$.
For $a=1/2$, $b=m$, $c=m+1/2$, the difference between the right
and left sides of the first inequality is
$m^2/2+3m/4+3/4>0$, and $c-(a+b-1)=1$.
Thus the published coefficient-sign criterion covers every $m>0$.
We include the proof for its self-contained treatment of strictness,
convergence, and the analytic logarithm. Positivity of the logarithmic
coefficients is also the classical infinite-divisibility consequence
of log-convex probability coefficients; Hansen's strict recursion
\cite[pp.~1832--1833]{Hansen1988} applies after normalizing the
coefficients of $F_m(tq)$ by $F_m(t)$, for any $0<t<1$.

\begin{lemma}\label{lem:Qcoeff}
For $m>0$ there are coefficients $b_n,d_n>0$ such that
\begin{equation}\label{eq:logs}
1-\frac1{F_m(q)}=\sum_{n\ge1}b_nq^n,\qquad
\log F_m(q)=\sum_{n\ge1}d_nq^n,
\end{equation}
where $|q|<1$, the logarithm is zero at $q=0$ and
$0<b_n\le d_n\le\frac{(\frac12)_n(m)_n}{n!(m+\frac12)_n}\le1$ for $n\ge1$.
\end{lemma}
\begin{proof}
The successive ratios of the coefficients in \eqref{eq:Fseries}
\begin{equation}\label{eq:ratios}
\rho_n:=\frac{n+\frac12}{n+1}\frac{n+m}{n+m+\frac12}
\end{equation}
are in $(0,1)$ and strictly increase in $n$: each factor has these
properties. Since the constant coefficient in \eqref{eq:Fseries} is one,
its coefficients lie in $(0,1]$ and form a strictly log-convex sequence.
Define $b_n$ initially as formal coefficients by
\begin{equation}\label{eq:reciprocal-recurrence}
\frac{(\frac12)_n(m)_n}{n!(m+\frac12)_n}
=\sum_{j=1}^n b_j
\frac{(\frac12)_{n-j}(m)_{n-j}}{(n-j)!(m+\frac12)_{n-j}},
\end{equation}
where $n\ge1$. Then $b_1=m/(2m+1)>0$. Multiplying the identity at $n-1$ by
$\rho_{n-1}$ and subtracting gives, for $n\ge2$,
\begin{equation}\label{eq:strictrec}
b_n=\sum_{j=1}^{n-1}b_j
\frac{(\frac12)_{n-1-j}(m)_{n-1-j}}{(n-1-j)!(m+\frac12)_{n-1-j}}
\bigl(\rho_{n-1}-\rho_{n-1-j}\bigr)>0
\end{equation}
by induction. Equation~\eqref{eq:reciprocal-recurrence} also bounds
$b_n$ above by the coefficient of $q^n$ in \eqref{eq:Fseries}.

For this coefficient proof, set $B(q):=\sum_{n\ge1}b_nq^n$.
This series converges for $|q|<1$ and
$(1-B)F_m=1$ there. For $0<t<1$,
$0<B(t)=1-1/F_m(t)<1$, so $|B(q)|\le B(|q|)<1$ on the disk.
It follows that $F_m$ has no zeros there and
\[
\log F_m(q)=-\log(1-B(q))=\sum_{k\ge1}\frac{B(q)^k}{k}.
\]
The coefficient of $q^n$ is at least $b_n>0$.
Conversely, comparison of coefficients in
$F_m=\exp(\sum_{n\ge1}d_nq^n)$ bounds $d_n$ above by the
coefficient of $q^n$ in \eqref{eq:Fseries}.
This proves all assertions, including convergence.
\end{proof}

\begin{theorem}[Legendre specialization of K\"ustner's theorem]\label{thm:Q}
The following is a consequence of K\"ustner's hypergeometric-ratio
theorem~\cite{Kustner2002}, as restated in
Dyachenko and Karp~\cite[Example~2]{DyachenkoKarp2022}.
For real $\nu>-1$ and $x>0$,
\begin{equation}\label{eq:Qhierarchy}
(-1)^k\frac{\mathrm d^k}{\mathrm dx^k}\log Q_\nu(\cosh x)>0,
\end{equation}
where $k=1,2,\ldots$.
Strict complete monotonicity in $x$ holds for
$-\frac{\mathrm d}{\mathrm dx}\log Q_\nu(\cosh x)$,
$\frac{\mathrm d^2}{\mathrm dx^2}\log Q_\nu(\cosh x)$, and
\begin{equation}\label{eq:Qremainder}
\log\left[
\frac{\Gamma(\nu+3/2)}{\sqrt\pi\,\Gamma(\nu+1)}
\expe^{(\nu+1)x}Q_\nu(\cosh x)\right].
\end{equation}
Equivalently, the first three
signs of \eqref{eq:Qhierarchy} give, for $z>1$,
\[
\begin{aligned}
&\frac{Q_\nu'(z)}{Q_\nu(z)}<0,\\
&(z^2-1)\left(\frac{Q_\nu'(z)}{Q_\nu(z)}\right)'
+z\frac{Q_\nu'(z)}{Q_\nu(z)}>0,\\
&\frac{\mathrm d}{\mathrm dz}\left[
(z^2-1)\left(\frac{Q_\nu'(z)}{Q_\nu(z)}\right)'
+z\frac{Q_\nu'(z)}{Q_\nu(z)}\right]<0.
\end{aligned}
\]
\end{theorem}
\begin{proof}
Equations~\eqref{eq:Qfactor} and \eqref{eq:logs} give, with $m=\nu+1$,
\begin{equation}\label{eq:Qlogseries}
\log Q_\nu(\cosh x)
=\log\frac{\sqrt\pi\,\Gamma(m)}{\Gamma(m+\frac12)}
-mx+\sum_{n\ge1}d_n\expe^{-2nx}.
\end{equation}
For $x\ge\varepsilon>0$ and every fixed $j\ge0$, the series of
absolute $j$th derivatives with respect to $x$ is bounded by
$\sum_{n\ge1}(2n)^j\expe^{-2n\varepsilon}<\infty$.
All termwise differentiations are therefore justified locally
uniformly on $(0,\infty)$. In particular,
\begin{align}
&-\frac{\mathrm d}{\mathrm dx}\log Q_\nu(\cosh x)
=m+\sum_{n\ge1}2nd_n\expe^{-2nx}>0,\label{eq:Qlogfirst}\\
&(-1)^k\frac{\mathrm d^k}{\mathrm dx^k}\log Q_\nu(\cosh x)
=\sum_{n\ge1}(2n)^kd_n\expe^{-2nx}>0,
\label{eq:Qloghigher}
\end{align}
where $k\ge2$ in \eqref{eq:Qloghigher}.
Every coefficient is positive; already $d_1=m/(2m+1)>0$
ensures strictness at every order. The expression
\eqref{eq:Qremainder} is exactly $\sum_{n\ge1}d_n\expe^{-2nx}$.
These series prove all three complete-monotonicity claims,
including order zero. The chain-rule calculation
underlying \eqref{eq:chainfirst}--\eqref{eq:chainthird}, applied
to $\log Q_\nu(z)$, gives the assertions in $z$.
\end{proof}

In addition, for $\nu>-1$ all ordinary argument derivatives satisfy
\[
(-1)^k\frac{\mathrm d^k}{\mathrm dz^k}\log Q_\nu(z)>0,
\qquad z>1,\quad k=1,2,\ldots.
\]
To see this, put $s=z-1$, $\phi(s)=\operatorname{arcosh}(1+s)$, and
$h(x)=-(\log Q_\nu(\cosh x))'$ as in \eqref{eq:Qlogfirst}.
The function $\phi'(s)=[s(s+2)]^{-1/2}$ is completely monotone.
Product and composition closure \cite[Theorems~1--2]{MillerSamko2001}
make $-\mathrm d\log Q_\nu(z)/\mathrm dz=\phi'(s)h(\phi(s))$
completely monotone. Its summand $m\phi'(s)$ is strictly completely
monotone, while the remainder is completely monotone, proving strictness.

Once complete monotonicity and nonconstancy of the three functions
in Theorem~\ref{thm:Q} are established, their strictness also follows
from Dubourdieu's theorem~\cite[p.~98]{Dubourdieu1940}; the series above
give the explicit Legendre representations.

Every positive power $Q_\nu(\cosh x)^a$, $a>0$, is strictly
completely monotone on $x>0$ for $\nu>-1$.
Complete monotonicity of positive powers is a general consequence of
logarithmic complete monotonicity \cite[Theorem~4.4]{Horn1967}.
Here strictness follows directly from
\[
Q_\nu(\cosh x)^a=
\left(\frac{\sqrt\pi\,\Gamma(m)}{\Gamma(m+\tfrac12)}\right)^a
\expe^{-amx}\exp\left(a\sum_{n\ge1}d_n\expe^{-2nx}\right).
\]
The last factor has a convergent power series in $\expe^{-2x}$ with
nonnegative coefficients and constant coefficient one. Locally uniform
termwise differentiation is justified as above; the positive leading
term with rate $am>0$ gives strictness at every order.
However, $\log Q_\nu(\cosh x)$ itself is not completely monotone.
The series \eqref{eq:Qlogseries} gives the following asymptotic result,
also consistent with \DLMF{14.8.E15}{(14.8.15)} after conversion
to the normalization of $Q_\nu$ in \eqref{eq:Qdef}:
\begin{equation}\label{eq:Qinfinity}
\log Q_\nu(\cosh x)
=\log\frac{\sqrt\pi\,\Gamma(m)}{\Gamma(m+\frac12)}
-mx+{\mathcal O}(\expe^{-2x})\to -\infty.
\end{equation}
Equivalently, $Q_\nu(z)\sim
\sqrt\pi\,\Gamma(m)(2z)^{-m}/\Gamma(m+\frac12)$ as $z\to\infty$.
At the other endpoint, \DLMF{14.8.E9}{(14.8.9)}, converted to
the normalization of $Q_\nu$ in \eqref{eq:Qdef} with $z=\cosh x$, gives
\begin{equation}\label{eq:Qzero}
Q_\nu(\cosh x)=-\log x+\log2-\gamma-\psi(m)+{\mathcal O}(x^2|\log x|),
\end{equation}
as $x\downarrow0$, where $\gamma$ is Euler's constant and $\psi:=\Gamma'/\Gamma$.
The hierarchy is asserted only for $x>0$. Its degree domain is not
claimed to classify every possible individual degree below $-1$.

\begin{remark}[The hypergeometric-ratio explanation]\label{rem:Kustner}
The probability-measure representation below is a consequence of
K\"ustner's hypergeometric-ratio theorem \cite{Kustner2002}, as restated
in Dyachenko and Karp~\cite[Example~2]{DyachenkoKarp2022}; see also
Ruscheweyh, Salinas and Sugawa~\cite[Lemma~6.1 in the author manuscript
dated 9 March 2007]{RSS2007}. For
$-1<a<c$ and $0<b<c$,
\[
\frac{{}_2F_1(a+1,b;c;w)}{{}_2F_1(a,b;c;w)}
=\int_{[0,1]}\frac{\dd\mu(t)}{1-wt}
\]
for a positive measure $\mu$ on $[0,1]$ of total mass one.
Our parameters $a=1/2$, $b=m$, $c=m+1/2$ meet both strict
inequalities for every $m>0$. We use the general positive-measure
statement, not the explicit density formula in that example, whose
additional hypotheses do not cover these parameters. Direct comparison of the hypergeometric coefficients gives
$wF_m'/F_m=\frac12({}_2F_1(3/2,m;m+1/2;w)/F_m-1)$.
Integrating from $0$ to $w$, with the logarithm normalized to vanish
at zero, gives
\[
\log F_m(w)=\frac12\int_{[0,1]}-\log(1-tw)\dd\mu(t)
=\sum_{n\ge1}\frac{w^n}{2n}\int_{[0,1]}t^n\dd\mu(t),
\]
where $|w|<1$. The logarithm series converges uniformly for $t\in[0,1]$ and
$|w|\le\rho<1$, justifying integration term by term.
Comparison with \eqref{eq:logs} yields
\begin{equation}\label{eq:moments}
nd_n=\frac12\int_{[0,1]}t^n\dd\mu(t),
\end{equation}
where $n\ge1$. Since $t^n\le t$ on $[0,1]$, this also gives the sharper bound
\[
0<d_n\le\frac{m}{(2m+1)n}<\frac1{2n},\qquad m>0,\quad n\ge1,
\]
with equality in the first upper bound at $n=1$.
Since $d_1=m/(2m+1)>0$, the measure is not concentrated at zero, so these
moments are positive at every order. Equation~\eqref{eq:moments} is a Hausdorff moment representation:
the numbers $2nd_n$ are the moments of $\mu$ of positive integer
order, with zeroth moment one; see \cite[Section~1.1]{RSS2007}.
Combining this representation with \eqref{eq:Qfactor} and the
locally uniform differentiations in the proof above gives
\eqref{eq:Qlogfirst}--\eqref{eq:Qloghigher} throughout $\nu>-1$.
Thus the full strict hierarchy is a specialization of this classical
theory.
Lemma~\ref{lem:Qcoeff} supplies an independent, self-contained route.
\end{remark}

\section{Fractional-order extension}\label{sec:fractional}

The signs in Theorem~\ref{thm:P} admit a sharp interpolation using
right-sided Liouville--Weyl derivatives. The endpoint $+\infty$ is natural
for the decaying functions considered here; Section~\ref{sec:literature}
compares other fractional formulations. Set
\begin{equation}\label{eq:Weyl}
\begin{aligned}
&I_-^\beta h(x):=\frac1{\Gamma(\beta)}\int_0^\infty
t^{\beta-1}h(x+t)\dd t,\\
&W^\alpha h:=\left(-\frac{\mathrm d}{\mathrm dx}\right)^N
I_-^{N-\alpha}h
=I_-^{N-\alpha}\left(-\frac{\mathrm d}{\mathrm dx}\right)^Nh,
\end{aligned}
\end{equation}
where $\beta>0$, $\alpha\ge0$, and $N$ is any integer with $N>\alpha$. We use this convention
on smooth functions on $[a,\infty)$ whose derivatives, including order zero,
decay exponentially at infinity, allowing polynomial factors.
Absolute convergence and integration by parts give independence of $N$,
$W^k=\left(-\frac{\mathrm d}{\mathrm dx}\right)^k$ for integers $k\ge0$, and the integral semigroup law
$I_-^\beta I_-^\gamma=I_-^{\beta+\gamma}$.
This uses the decay endpoint of the half-line and gives
$W^\alpha \expe^{-\lambda x}=\lambda^\alpha \expe^{-\lambda x}$ for $\lambda>0$;
see Ferrari~\cite{Ferrari2018} for the classical Weyl--Marchaud framework.

\begin{theorem}[Sharp fractional interpolation]\label{thm:fractionalP}
For each $\nu>0$, let
$f_\nu(x):=\frac{\mathrm d^2}{\mathrm dx^2}\log P_\nu(\cosh x)$.
For every real $\alpha\ge0$, $W^\alpha f_\nu$ exists, and
\begin{equation}\label{eq:fractionalP}
\bigl[W^\alpha f_\nu(x)>0\text{ for every }x>0\bigr]
\quad\Longleftrightarrow\quad 0\le\alpha\le1.
\end{equation}
For every $\alpha>1$, $W^\alpha f_\nu$ takes both positive and negative
values on $(0,\infty)$. For $1<\alpha\le2$, it is negative near zero.
\end{theorem}
\begin{proof}
Lemma~\ref{lem:Ppositive} gives smoothness and evenness at zero.
The expansion \eqref{eq:Porigin}, with $\lambda=\nu(\nu+1)$,
gives $f_\nu'(0)=0$ and $f_\nu''(0)=-\lambda(3\lambda+2)/8<0$.
To verify the required decay, \eqref{eq:Pintegral}, with $q=\expe^{-2x}$,
gives $P_\nu(\cosh x)=\expe^{\nu x}{}_2F_1(-\nu,\tfrac12;1;1-q)$.
The connection and limiting formulas \DLMF{15.8.E4}{(15.8.4)}
and \DLMF{15.8.E10}{(15.8.10)} imply
\begin{equation}\label{eq:fractionalPtail}
f_\nu(x)\sim
\begin{cases}
(2\nu+1)^2K_\nu\, \expe^{-(2\nu+1)x},&0<\nu<\tfrac12,\\
2x\expe^{-2x},&\nu=\tfrac12,\\
\dfrac{4\nu}{2\nu-1}\expe^{-2x},&\nu>\tfrac12,
\end{cases}
\end{equation}
where $K_\nu=\frac{\Gamma(-\nu-\tfrac12)\Gamma(\nu+1)}
{\Gamma(-\nu)\Gamma(\nu+\tfrac12)}>0$ for $0<\nu<\tfrac12$.
Indeed, for $\nu+\tfrac12\notin\mathbb Z$, $\expe^{-\nu x}P_\nu(\cosh x)$
has convergent analytic and $q^{\nu+1/2}$ branches at $q=0$.
The former has constant $c_\nu=\Gamma(\nu+\tfrac12)/(\sqrt\pi\Gamma(\nu+1))>0$
and normalized $q$ coefficient $\nu/(2\nu-1)$; the latter's leading
coefficient divided by $c_\nu$ is $K_\nu$ when $0<\nu<\tfrac12$.
At $\nu=\tfrac12$, the limiting formula gives the separate expansion
$\expe^{-\nu x}P_\nu(\cosh x)/c_\nu
=1-\tfrac14q\log q+{\mathcal O}(q)$.
For the remaining resonances $\nu=n+\tfrac12$, $n\ge1$, put
$N=n+1\ge2$ and $U(q)=c_\nu^{-1}\expe^{-\nu x}P_\nu(\cosh x)$.
Formula \DLMF{15.8.E10}{(15.8.10)} gives the convergent expansion
\[
U(q)=A(q)+q^NB(q)\log q,
\]
where $A$ and $B$ are analytic near zero and $A(0)=1$.
The transformed Gauss equation is
\[
q(1-q)U''+\left[\tfrac12-\nu+(\nu-\tfrac32)q\right]U'
+\tfrac\nu2U=0.
\]
Its constant term gives $A'(0)=\nu/(2\nu-1)$, and hence
\[
U(q)=1+\frac{\nu}{2\nu-1}q+
{\mathcal O}\bigl(q^2(1+|\log q|)\bigr).
\]
Because the remainder comes from convergent analytic and logarithmic
series, every fixed power of $q\,\mathrm d/\mathrm dq$ preserves
this order. The same holds after taking $\log U$, by the convergent
expansion of $\log(1+(U-1))$ near $U=1$.
Using $\mathrm d/\mathrm dx=-2q\,\mathrm d/\mathrm dq$ therefore yields,
for every fixed integer $j\ge0$,
\[
f_\nu^{(j)}(x)=(-2)^j\frac{4\nu}{2\nu-1}\expe^{-2x}
+{\mathcal O}\bigl((1+x)\expe^{-4x}\bigr).
\]
This proves the last line of \eqref{eq:fractionalPtail} at every
remaining resonance. Taking logarithms and differentiating the
convergent expansions in the other cases proves the other lines and
exponential decay with polynomial factors for every fixed derivative order. Thus \eqref{eq:Weyl} applies
with $a=0$, and $W^\alpha f_\nu$ is continuous there by dominated convergence.

For $\alpha=0,1$, Theorem~\ref{thm:P} gives
$W^0f_\nu=f_\nu>0$ and $W^1f_\nu=-f_\nu'>0$.
For $0<\alpha<1$, the convergent positive-kernel integral gives
\begin{equation}\label{eq:fractionalPpositive}
W^\alpha f_\nu(x)=\frac1{\Gamma(1-\alpha)}
\int_0^\infty t^{-\alpha}[-f_\nu'(x+t)]\dd t>0.
\end{equation}

Put $\kappa_\nu=\min\{2\nu+1,2\}$. The same differentiated expansions
give $\left(-\frac{\mathrm d}{\mathrm dx}\right)^Nf_\nu(x)\sim\kappa_\nu^Nf_\nu(x)$ for every fixed integer $N$.
For $N>\alpha$, division by the leading term of $f_\nu(x)$ in
\eqref{eq:Weyl} leaves an integrable majorant
$C t^{N-\alpha-1}(1+t)\expe^{-\kappa_\nu t}$ for large $x$.
The factor $1+t$ includes the resonant case. Hence
$W^\alpha f_\nu(x)\sim\kappa_\nu^\alpha f_\nu(x)>0$ as $x\to\infty$.
For any $\alpha>1$, absolute Fubini and the beta integral now yield
\begin{eqnarray}
&&\hspace{-0.5cm}\frac1{\Gamma(\alpha-1)}\int_0^\infty t^{\alpha-2}W^\alpha f_\nu(t)\dd t
=\left[I_-^{\alpha-1}I_-^{N-\alpha}
\left(-\frac{\mathrm d}{\mathrm dx}\right)^Nf_\nu\right](0)\notag\\
&&\hspace{0.25cm}=\left[I_-^{N-1}\left(-\frac{\mathrm d}{\mathrm dx}\right)^N
f_\nu\right](0)=-f_\nu'(0)=0.\label{eq:fractionalmoment}
\end{eqnarray}
The absolute double integral is
$\Gamma(N-1)^{-1}\int_0^\infty u^{N-2}|f_\nu^{(N)}(u)|\dd u<\infty$;
repeated integration by parts proves the last equality, with all
boundary terms at infinity zero. Since $W^\alpha f_\nu$ is continuous
and positive for large $x$, its zero integral against the strictly
positive weight in \eqref{eq:fractionalmoment} forces a negative value.
This includes every integer $\alpha>1$.

Finally, if $1<\alpha<2$, integration by parts and $f_\nu'(t)={\mathcal O}(t)$ give
\[
W^\alpha f_\nu(0)=\frac1{\Gamma(2-\alpha)}\int_0^\infty
t^{1-\alpha}f_\nu''(t)\dd t
=\frac{\alpha-1}{\Gamma(2-\alpha)}\int_0^\infty t^{-\alpha}f_\nu'(t)\dd t<0.
\]
Both endpoint terms vanish. Continuity proves the local assertion;
at $\alpha=2$ use $W^2f_\nu(0)=f_\nu''(0)<0$.
\end{proof}

\begin{remark}[The same approach for the normalized second-kind remainder]\label{rem:fractionalQ}
The right-sided Liouville--Weyl approach also applies to $Q_\nu$ after
normalization. For $m=\nu+1>0$, let $D_m=\sqrt\pi\Gamma(m)/\Gamma(m+\tfrac12)$ and
$H_m(x)=\log[\expe^{mx}Q_{m-1}(\cosh x)/D_m]$, the remainder in
\eqref{eq:Qremainder}. By \eqref{eq:Qlogseries} and Lemma~\ref{lem:Qcoeff},
\begin{equation}\label{eq:fractionalQ}
H_m(x)=\sum_{n\ge1}d_n\expe^{-2nx},\qquad
W^\alpha H_m(x)=\sum_{n\ge1}d_n(2n)^\alpha \expe^{-2nx}>0
,
\end{equation}
where $\alpha\ge0$ and $x>0$.
Indeed, $0<d_n\le1$ gives locally uniform convergence with all
integer derivatives. Applying $I_-^{N-\alpha}$ to the positive series
for $\left(-\frac{\mathrm d}{\mathrm dx}\right)^NH_m$, Tonelli's theorem and the gamma integral give the second
formula. The operator applies on $[a,\infty)$ for any $a>0$.
This is a standard Liouville--Weyl/Laplace-transform consequence of the
positive exponential expansion, whose coefficient-theoretic background
is given in Remark~\ref{rem:Kustner}.
Normalization is essential: the affine term in
$\log Q_{m-1}(\cosh x)=\log D_m-mx+H_m(x)$ makes the integral-first
precursor $I_-^{N-\alpha}\log Q_{m-1}(\cosh x)$ in
\eqref{eq:Weyl} diverge for every $N>\alpha$, including integer
target orders. Ordinary integer derivatives of the unnormalized
logarithm still exist directly; the fractional construction here is
applied to $H_m$.
\end{remark}

\noindent\emph{A general complete-monotonicity consequence.}
Preservation of complete monotonicity by positive-kernel integrals
and right-sided fractional integrals, under their convergence
hypotheses, is classical; see Miller and Samko
\cite[Theorem~4 and Remark~1]{MillerSamko2001} and Vojta
\cite[Theorem~1.2 and its preceding hypotheses]{Vojta2014}.
Together with Dubourdieu's strictness theorem~\cite[p.~98]{Dubourdieu1940},
these are antecedents of the following consequence. We give the
measure argument to specify convergence and the zero-frequency atom,
using Bernstein--Widder \cite[Chapter~IV, \S12]{Widder1946} and the
Weyl--Marchaud convention \cite{Ferrari2018,SamkoKilbasMarichev1993}.
For a nonconstant completely monotone function
$h(x)=\int_{[0,\infty)}\expe^{-xt}\dd\mu(t)$ with $\mu\ge0$, extend the convention above
by using the derivative-first expression
$W^\alpha h:=I_-^{N-\alpha}(-\mathrm d/\mathrm dx)^Nh$ for
$\alpha>0$ and any integer $N>\alpha$. Then
\[
(-1)^j\frac{\mathrm d^j}{\mathrm dx^j}W^\alpha h(x)
=\int_{(0,\infty)}t^{\alpha+j}\expe^{-xt}\dd\mu(t)>0,
\]
where $j\ge0$ is an integer and $x>0$. Indeed, for $p>0$,
$t^p\expe^{-xt}\le(2p/(ex))^p\expe^{-xt/2}$, so every displayed moment is
finite. Tonelli's theorem and the gamma integral give the formula
for $j=0$ and independence of $N$; the same bound locally uniformly
in $x$ justifies all differentiations. Nonconstancy is equivalent to
$\mu((0,\infty))>0$, giving strictness. Thus $W^\alpha h$ is itself
strictly completely monotone at every positive order; constants are
annihilated, and positive integer orders agree with $(-\mathrm d/\mathrm dx)^k$.
The atom at $t=0$ is killed at every positive order. Define $W^0h=h$
separately; this recovers Dubourdieu's conclusion, although
$\lim_{\alpha\downarrow0}W^\alpha h=h-\mu(\{0\})$.
Outside the decay class of \eqref{eq:Weyl}, its integral-first precursor
need not converge, so that expression is not asserted for every
completely monotone $h$. For $H_m$ the representing measure is
$\sum_{n\ge1}d_n\delta_{2n}$, and both expressions agree.
Thus the two $P_\nu$ derivative signs are precisely the endpoints of
the sharp positivity interval $0\le\alpha\le1$, whereas the normalized
$Q_\nu$ remainder supports every nonnegative order. The positive-kernel
and zero-moment arguments are general; the Legendre consequence uses
the established signs, regular endpoint, and decay.

\section{Product inequality and the ellipse-perimeter specialization}\label{sec:consequences}

\begin{corollary}\label{cor:product}
For $\nu>0$ and all real $x,y$,
\begin{equation}\label{eq:product}
\begin{aligned}
\max\{P_\nu(\cosh x),P_\nu(\cosh y)\}^2
&\le P_\nu(\cosh(x+y))P_\nu(\cosh(x-y))\\
&\le P_\nu(\cosh x)^2P_\nu(\cosh y)^2.
\end{aligned}
\end{equation}
Equality in either bound holds if and only if $xy=0$.
\end{corollary}
\begin{proof}
By evenness of $\log P_\nu(\cosh x)$, it suffices to take $x,y\ge0$.
For the lower bound, strict convexity gives
$\log P_\nu(\cosh(x+y))+\log P_\nu(\cosh(x-y))
\ge2\log P_\nu(\cosh x)$, strictly if $y>0$; interchanging $x,y$
gives the other bound. If $x,y>0$ both are strict, and if $xy=0$
equality follows from $P_\nu(1)=1$.
For the upper bound, fix $y$ and write
\begin{eqnarray*}
&&\hspace{-0.5cm}\log P_\nu(\cosh(x+y))+\log P_\nu(\cosh(x-y))-2\log P_\nu(\cosh x)\\
&&=\int_0^y\int_{x-a}^{x+a}\frac{\mathrm d^2}{\mathrm dt^2}\log P_\nu(\cosh t)\dd t\dd a.
\end{eqnarray*}
The second derivative of $\log P_\nu(\cosh t)$ is even and strictly
decreasing on $(0,\infty)$ by Theorem~\ref{thm:P}.
For $x,a>0$, the derivative in $x$ of the inner integral is
\[
\left.\frac{\mathrm d^2}{\mathrm dt^2}\log P_\nu(\cosh t)\right|_{t=x+a}
-\left.\frac{\mathrm d^2}{\mathrm dt^2}\log P_\nu(\cosh t)\right|_{t=x-a}<0,
\]
because $x+a>|x-a|$. Thus for $x,y>0$ the second difference is
strictly less than its value at $x=0$, namely
$2\log P_\nu(\cosh y)$, since $\log P_\nu(1)=0$.
Exponentiation proves \eqref{eq:product}. Equality is immediate if $xy=0$.
\end{proof}

\begin{remark}[Negative-degree symmetry]\label{rem:negative-degree}
For real $\nu<-1$, put $\mu:=-\nu-1>0$.
The symmetry $P_\nu(z)=P_{-\nu-1}(z)=P_\mu(z)$ follows directly
from \eqref{eq:Pdef} by interchanging the numerator parameters.
All results established here for positive degree that depend only
on the Legendre function of the first kind and its argument therefore
extend to $\nu<-1$, including $C_\nu=C_\mu>0$ and
$C_\nu'=C_\mu'<0$ on $z>1$, the corresponding $x$-coordinate
derivative statements, and the product consequences.
Any explicit degree-dependent constant or exponent must be evaluated
at $\mu$; for example, the sharp first-derivative upper constant in
Lemma~\ref{lem:Ppositive} is $\mu$.
This reduction does not cover $-1<\nu<0$, since then
$-\nu-1\in(-1,0)$.
\end{remark}

\subsection{Ellipse normalization and the perimeter consequence}\label{sec:ellipse}

For the ellipse application only, introduce $r:=x/2$, so that
$z=\cosh(2r)$. If the semiaxes are $a\ge b>0$, then
$r=\frac12\log(a/b)$ and $x=\log(a/b)$.
The classical perimeter formula and complete elliptic integral, in
the modulus convention, are
\cite[\href{https://dlmf.nist.gov/19.30.E4}{(19.30.4)},
\href{https://dlmf.nist.gov/19.30.E5}{(19.30.5)},
\href{https://dlmf.nist.gov/19.2.E5}{(19.2.5)},
\href{https://dlmf.nist.gov/19.2.E8}{(19.2.8)}]{NIST:DLMF}:
\begin{equation}\label{eq:perimeter}
\mathcal P(a,b)=4aE(k),\qquad
E(k)=\int_0^{\pi/2}\sqrt{1-k^2\sin^2\theta}\dd\theta,
\end{equation}
where $k^2=1-b^2/a^2$ and $0\le k<1$.
Dividing both semiaxes by $\sqrt{ab}$ gives $\expe^r,\expe^{-r}$, with area
$\pi$. The classical half-degree identity \DLMF{14.5.E24}{(14.5.24)} is
\begin{equation}\label{eq:halfdegree}
P_{\frac12}(\cosh x)=\frac2\pi \expe^{x/2}
E\bigl(\sqrt{1-\expe^{-2x}}\bigr),
\end{equation}
where $x>0$.
Consequently, writing $\mathcal P(r):=\mathcal P(\expe^r,\expe^{-r})$ and
substituting $x=2r$,
\begin{equation}\label{eq:introellipse}
\frac{\mathcal P(r)}{2\pi}=P_{\frac12}(\cosh(2r)).
\end{equation}
The circle follows by continuity; negative $r$ follows by axis exchange.
For general semiaxes, perimeter scales by $\sqrt{ab}$, so
\[
\frac{\mathcal P(a,b)}{2\pi\sqrt{ab}}=P_{\frac12}(\cosh(2r)).
\]
These classical identities extend the area-$\pi$ model to any fixed area.
Directly, the arc-length integral for the semiaxes $\expe^r,\expe^{-r}$ is
$4\int_0^{\pi/2}(\expe^{2r}\sin^2\theta+\expe^{-2r}\cos^2\theta)^{1/2}\dd\theta$,
so \eqref{eq:introellipse} is also the case $\nu=1/2$, $x=2r$ of
\eqref{eq:angular}.

The chain rule translates the analytic results to the ellipse parameter:
\[
\begin{aligned}
&\frac{\mathrm d}{\mathrm dr}\log P_\nu(\cosh(2r))
=2\sinh(2r)\frac{P_\nu'(\cosh(2r))}{P_\nu(\cosh(2r))},\\
&\frac{\mathrm d^2}{\mathrm dr^2}\log P_\nu(\cosh(2r))=4C_\nu(\cosh(2r)),\\
&\frac{\mathrm d^3}{\mathrm dr^3}\log P_\nu(\cosh(2r))=8\sinh(2r)C_\nu'(\cosh(2r)).
\end{aligned}
\]
In particular, the sharp bound of Lemma~\ref{lem:Ppositive} becomes
$0<\frac{\mathrm d}{\mathrm dr}\log P_\nu(\cosh(2r))<2\nu$ for $r>0$, with this
derivative tending to $2\nu$ as $r\to\infty$. It is zero at $r=0$
and changes sign for negative $r$.
At $\nu=1/2$, Lemma~\ref{lem:Ppositive} gives strict increase and
strict convexity of $\log\mathcal P(r)$ for $r>0$;
Theorem~\ref{thm:P} gives strict decrease of its
second derivative $4C_{\frac12}(\cosh(2r))$.
Its first derivative is strictly less than $1$ and tends to $1$.
Substituting $x=2r$, $y=2s$ in Corollary~\ref{cor:product} gives
\[
\mathcal P(r+s)\mathcal P(r-s)
\le\frac{\mathcal P(r)^2\mathcal P(s)^2}{(2\pi)^2},
\]
with equality exactly when $rs=0$.
The first-derivative monotonicity, log-convexity, sharp bound, and limit
already follow from Anderson, Qiu, Vamanamurthy and Vuorinen
\cite[Lemma~5.2(6)]{AQVV2000}. Indeed, with $k^2=1-\expe^{-4r}$,
\[
\frac{\mathrm d}{\mathrm dr}\log\mathcal P(r)
=1-2\frac{(1-k^2)(K(k)-E(k))}{k^2E(k)},
\]
where $K(k)$ is the complete elliptic integral of the first kind
\DLMF{19.2.E8}{(19.2.8)}. Their quotient decreases strictly from
$1/2$ to $0$ on $0<k<1$, with pointwise negative derivative as in
their proof. This gives strict convexity and the sharp limiting
first-derivative constant $1$. The decreasing second derivative and
the product consequence above are the further conclusions here.
The coordinate conversion is
\[
\frac{\mathrm d}{\mathrm dr}=
\frac{2(1-k^2)}{k}\frac{\mathrm d}{\mathrm dk}\] 
for $r>0$.

\subsection{Failure of complete monotonicity for the second logarithmic derivative}\label{sec:Plimit}

The stronger $Q_\nu$ hierarchy does not hold for the second derivative
of $\log P_\nu(\cosh x)$. If $\lambda:=\nu(\nu+1)$, expansion of
\eqref{eq:Pdef} gives
\[
P_\nu(1+h)=1+\frac\lambda2h+
\frac{\lambda(\lambda-2)}{16}h^2+{\mathcal O}(h^3).
\]
Using $\cosh x-1=x^2/2+x^4/24+{\mathcal O}(x^6)$ yields
\begin{equation}\label{eq:Porigin}
\log P_\nu(\cosh x)
=\frac\lambda4x^2-\frac{\lambda(3\lambda+2)}{192}x^4
+{\mathcal O}(x^6).
\end{equation}
Consequently,
\[
\left.\frac{\mathrm d^4}{\mathrm dx^4}\log P_\nu(\cosh x)\right|_{x=0}=-\frac{\lambda(3\lambda+2)}8<0.
\]
For every $\nu>0$, the second derivative of
$\log P_\nu(\cosh x)$ therefore fails complete monotonicity
in $x$ near zero. This does not address complete monotonicity of the
same second derivative when expressed as a function of $x^2$.

\section{Why the Legendre differential equation alone is insufficient}\label{sec:SL}

In the Sturm--Liouville form used in \DLMF{1.13.E26}{(1.13.26)},
equation~\eqref{eq:ode} has the form $-(py')'+qy=\Lambda wy$
with $p=z^2-1$, $q=0$, $w=1$, and $\Lambda=-\nu(\nu+1)$.
The coordinate was given in \eqref{eq:coordinate}. The full
Liouville transformation \DLMF{1.13.E30}{(1.13.30)} also
rescales the solution to $(z^2-1)^{1/4}y(z)$;
our statements about second logarithmic derivatives in $x$ concern
$y$, without that rescaling.
This coordinate connection is exact, but no self-adjoint boundary
value problem or eigenfunction-zero application is asserted.
In particular $z=1$ is a singular endpoint, and both selected
solutions are zero-free on the intervals used here.

We now answer the question posed in the Introduction: does a
positive solution of the same equation necessarily have a strictly
decreasing second logarithmic derivative with respect to $x$, where
$z=\cosh x$? We construct a globally positive degree-one solution
for which that quantity is positive throughout $z>1$, but its derivative
with respect to $z$ is positive at $z=2$. Set
\begin{equation}\label{eq:counter}
c:=\frac{12}{7-6\log3},\qquad
Y(z):=z+c\left(\frac z2\log\frac{z+1}{z-1}-1\right).
\end{equation}
The expression in parentheses is the Legendre function of
the second kind $Q_1(z)$ of degree one \DLMF{14.5.E10}{(14.5.10)},
with the same normalization since the factor in
\DLMF{14.3.E10}{(14.3.10)} is $\Gamma(2)=1$; it is positive on $z>1$.
Moreover $c>0$: the series
$\log3=1+\sum_{n\ge1}4^{-n}/(2n+1)<10/9<7/6$ proves this
without numerical approximation. Thus $Y>0$ on $(1,\infty)$
and $((z^2-1)Y')'=2Y$.
In fact $C_Y(z):=(z^2-1)(Y'/Y)'+zY'/Y>0$ on $z>1$.
For positive functions $A,B$, the second derivative of $\log(A+B)$
is the weighted mean of $(\log A)''$ and $(\log B)''$, plus the
nonnegative weighted variance of their first logarithmic derivatives.
Apply this in $x$ with $A=\cosh x$ and $B=cQ_1(\cosh x)$:
both second logarithmic derivatives are positive by
Lemma~\ref{lem:Ppositive} and Theorem~\ref{thm:Q}.
Direct evaluation gives
\[
\frac{Y'(2)}{Y(2)}=-\frac12,\qquad
\left.\left(\frac{Y'}Y\right)'\right|_{z=2}=\frac{13}{12},
\]
and hence
\[
\begin{aligned}
&\left[(z^2-1)\left(\frac{Y'}Y\right)'+z\frac{Y'}Y\right]_{z=2}
=\frac94,\\
&\left.\frac{\mathrm d}{\mathrm dz}\left[
(z^2-1)\left(\frac{Y'}Y\right)'+z\frac{Y'}Y\right]\right|_{z=2}
=\frac7{12}>0.
\end{aligned}
\]
The last value follows either by differentiation or by the algebra
leading to \eqref{eq:Balgebra}, which uses only the differential
equation.
Thus $C_Y>0$ throughout $z>1$, while $C_Y'(2)=7/12>0$:
even global positivity of the solution and of its second logarithmic
derivative does not force decrease of that derivative.

The proof of Theorem~\ref{thm:P} uses more: the selected regular
solution, positivity of $P_\nu'/P_\nu$ and of the second
logarithmic derivative $C_\nu$, and the vanishing endpoint term in
\eqref{eq:IF}.
The singular Legendre function of the second kind $Q_\nu$ does
not satisfy that endpoint
argument. Its proof instead uses \eqref{eq:Qfactor} and coefficient
positivity. Riccati-based comparison results such as
\cite[Theorem~1]{Segura2012} bound a solution relative to a
characteristic root under additional monotonicity and endpoint
hypotheses. No implication from that theorem to the inequality
$C_\nu'(z)<0$, where the derivative is taken with respect to $z$,
has been established here. We do not
claim that a more general theorem with suitable hypotheses cannot
exist.

\section{Relation to known inequalities and remaining questions}\label{sec:literature}

The definitions, integral representations, coordinate transformation,
and elliptic-integral identities are classical background. The
positivity assertion $C_\nu>0$ follows from the AVV criterion
\cite{AVV2007}, as described after Lemma~\ref{lem:Ppositive}.
The further first-kind assertion proved here is $C_\nu'<0$ for every
$\nu>0$, together with its integral identity \eqref{eq:Pidentity}. The product inequality is a consequence.
The hierarchy for the Legendre function of the second kind is a
specialization of classical coefficient and ratio theory over its
full stated degree range; Lemma~\ref{lem:Qcoeff} and
Remark~\ref{rem:Kustner} give the two routes after \eqref{eq:Qfactor}.
The Taylor obstruction and positive-solution counterexample clarify
the scope of these assertions.

A first distinction is the variable in which an inequality is
asserted. Classical Tur\'an inequalities compare neighboring integer
degrees; for example, \DLMF{18.14.E10}{(18.14.10)} concerns
Legendre polynomials on $[-1,1]$. On the interval $z\ge1$,
Do\v{s}li\'c \cite[Section~2 and Corollary~4.6]{Doslic2005} proves
that, with $z$ fixed, $(P_n(z))_{n\ge0}$ is log-convex and
$(P_n(z)/n!)_{n\ge0}$ is log-concave. These degree
inequalities are different from the sign of an argument derivative
$C_\nu'(z)$ for arbitrary real $\nu>0$. Neither comparison alone
provides that derivative sign.

A related lower product comparison is discussed by
Shishkina and Sitnik \cite[Section~8.3.4]{ShishkinaSitnik2020}.
In the present domain it is part of the strict two-sided inequality
\[
P_\nu(\sqrt{1+\alpha})^2<P_\nu(1+2\alpha)
<P_\nu(\sqrt{1+\alpha})^4,\qquad \nu>0,\quad\alpha>0.
\]
Indeed, write $\alpha=\sinh^2t$ with $t>0$.
Strict convexity of $\log P_\nu(\cosh t)$ and its value zero at
$t=0$ give the lower bound; Corollary~\ref{cor:product} with $x=y=t$
gives the upper bound. Convexity alone does not give the upper bound
or the negative third derivative: $t^2+t^4$ illustrates the distinction.
Related Legendre-kernel estimates occur in Katrakhov and Sitnik
\cite{KatrakhovSitnik1995}; transmutation background is discussed in
Sitnik's surveys \cite{Sitnik2010,Sitnik2017}. These comparisons do
not identify an earliest source for the displayed formulation.

Ratios of contiguous hypergeometric functions provide another
relevant framework \cite{DyachenkoKarp2022}. Direct differentiation
of \eqref{eq:Pdef} gives
\[
\frac{P_\nu'(z)}{P_\nu(z)}=\frac{\nu(\nu+1)}2
\frac{{}_2F_1\left(1-\nu,\nu+2;2;\frac{1-z}{2}\right)}
{{}_2F_1\left(-\nu,\nu+1;1;\frac{1-z}{2}\right)},
\]
where $z>1$.
This is an integer-shift ratio, but the simple integral in
\cite[Example~3]{DyachenkoKarp2022} requires conditions including
$c>a+b$, whereas the direct parameters have $c=a+b=1$.
The representation also assumes the zero-free conditions of
\cite[Theorem~4]{DyachenkoKarp2022}. This failed direct
specialization excludes neither transformed parameters nor other
representations. Related ratio theory is developed by
Belevitch \cite{Belevitch1982} and Ismail and Kelker
\cite{IsmailKelker1979}; the comparison here does not derive
the sign of $C_\nu'$ from those results.

Segura's more recent treatment
\cite[Theorem~6.3 of arXiv:2408.05573v1]{Segura2025} gives ratio
bounds for $a,b,c>0$ with $c>ab/(a+b+1)$ and argument in $(0,1)$.
The direct parameters in the display above do not meet these
hypotheses. A Pfaff transformation
\DLMF{15.8.E1}{(15.8.1)} gives positive upper parameters
$a=b=\nu+1$, $c=1$, with argument $(z-1)/(z+1)$; the stated
condition then holds for $0<\nu<\sqrt2$.
The same theorem extends the upper bound to
$c>(ab-2)/(a+b+3)$, giving the larger range $0<\nu<\sqrt6$
for that bound. These ranges must not be conflated, and a pointwise
ratio bound cannot be differentiated to infer the sign of $C_\nu'$.
Whether Segura's general comparison machinery, or a different
transformation of the ratio theory, implies
Theorem~\ref{thm:P} remains unresolved.

The ellipse identity \eqref{eq:introellipse} is classical.
Section~\ref{sec:ellipse} explains the AQVV antecedent for its
first-derivative assertions and distinguishes the strict decrease of
the second derivative and the product consequences. Olteanu
\cite[Section~4]{Olteanu2014} gives related perimeter bounds;
pointwise bounds cannot simply be differentiated to obtain a
third-derivative sign.

The established consequences here are the product inequality,
ellipse interpretation, and the sharp fractional interpolation in
Section~\ref{sec:fractional}. Further questions concern a broader
Sturm--Liouville theorem with hypotheses specifying the distinguished
solution and its endpoint behavior,
the relationship to general hypergeometric-ratio theory, and
complete monotonicity of the second logarithmic derivative of the
Legendre function of the first kind when expressed in variables
such as $x^2$.

The choice of fractional operator reflects the endpoint geometry.
The right-sided Liouville--Weyl formulation in Section~\ref{sec:fractional}
is especially natural for $f_\nu$ and the normalized $Q_\nu$ remainder,
which decay at $+\infty$. Marchaud derivatives use hypersingular integrals
of finite differences, without preliminary integer differentiation;
under suitable smoothness and decay they agree with the corresponding
Liouville derivatives \cite{Ferrari2018,SamkoKilbasMarichev1993}.
Local H\"older conditions are sufficient hypotheses in some formulations,
rather than an additional obstruction for the smooth functions used here.
The integral representation \eqref{eq:Weyl} makes the semigroup argument
and weighted-moment identity \eqref{eq:fractionalmoment} transparent.
Left-sided Riemann--Liouville and Caputo formulations based at zero
instead involve integration over $[0,x]$ and the finite endpoint
\cite{SamkoKilbasMarichev1993,Podlubny1999}. They remain legitimate
alternatives, but their endpoint terms and sign properties require a
separate analysis; the sharp positivity interval proved here is specific
to the stated right-sided convention.

\section*{Acknowledgments}

The authors thank Horst Alzer for his careful reading of the
manuscript and for several helpful comments and suggestions. In particular,
we are grateful to him for drawing our attention to Dubourdieu's theorem
on strict complete monotonicity and to Widder's classical treatment of
completely monotone functions, for raising the question of the sharpness
of the derivative bound, and for supplying the cyclic-inequality
application of Lemma~\ref{lem:Ppositive}.

\section*{Funding}

The authors received no funding for this research.

\section*{Competing Interests}
The authors declare that they have no competing interests.

\section*{Data Availability}

Data sharing is not applicable to this article, as no datasets were generated or analyzed during the current study.

\section*{Authors' Contributions}

Both authors contributed to the conception and development of the research, the mathematical analysis, and the preparation of the manuscript. Both authors read and approved the final manuscript.

\section*{AI assistance and author responsibility}

Varchas Y.~Hebbale initiated and directed the project and incorporated AI tools into the research workflow. Howard S.~Cohl subsequently undertook a detailed review of the work and joined the project as a co-author, contributing to the mathematical presentation, terminology, assessment of the relevant literature, verification of sources, and revision of the manuscript. Both authors take responsibility for the mathematical content, citations, and final manuscript. The question of historical priority concerning the principal result for the first-kind case remains unresolved.


\begin{thebibliography}{10}

\bibitem{AlzerKwong2021}
H.~Alzer and M.~K. Kwong.
\newblock Some inequalities for the {Riemann} zeta function.
\newblock {\em Rendiconti dell'Istituto di Matematica dell'Universit\`a di
  Trieste}, 53:1--11, 2021.
\newblock Article 5. \url{https://doi.org/10.13137/2464-8728/31872}.

\bibitem{AQVV2000}
G.~D. Anderson, S.-L. Qiu, M.~K. Vamanamurthy, and M.~Vuorinen.
\newblock Generalized elliptic integrals and modular equations.
\newblock {\em Pacific Journal of Mathematics}, 192(1):1--37, 2000.
\newblock \url{https://msp.org/pjm/2000/192-1/pjm-v192-n1-p01-p.pdf}.

\bibitem{AVV2007}
G.~D. Anderson, M.~K. Vamanamurthy, and M.~Vuorinen.
\newblock Generalized convexity and inequalities.
\newblock {\em Journal of Mathematical Analysis and Applications},
  335:1294--1308, 2007.
\newblock \url{https://doi.org/10.1016/j.jmaa.2007.02.016}.

\bibitem{BVV2011}
{\'A}.~Baricz, J.~Vesti, and M.~Vuorinen.
\newblock On {Kaluza}'s sign criterion for reciprocal power series.
\newblock {\em Annales Universitatis Mariae Curie-Sk{\l}odowska, Sectio A},
  65(2):1--16, 2011.
\newblock \url{https://doi.org/10.2478/v10062-011-0009-2}.

\bibitem{Belevitch1982}
V.~Belevitch.
\newblock The {Gauss} hypergeometric ratio as a positive real function.
\newblock {\em SIAM Journal on Mathematical Analysis}, 13(6):1024--1040, 1982.
\newblock \url{https://doi.org/10.1137/0513073}.

\bibitem{ChenQi2005}
C.-P. Chen and F.~Qi.
\newblock Logarithmically complete monotonicity properties for the gamma
  functions.
\newblock {\em The Australian Journal of Mathematical Analysis and
  Applications}, 2(2):1--9, 2005.
\newblock Article 8.
  \url{https://ajmaa.org/searchroot/files/pdf/v2n2/v2i2p8.pdf}.

\bibitem{NIST:DLMF}
{\it NIST Digital Library of Mathematical Functions}.
\newblock \href{https://dlmf.nist.gov/}{{\bf\tt\normalsize
  https://dlmf.nist.gov/}}, Release 1.2.8 of 2026-09-15.
\newblock F.~W.~J. Olver, A.~B. {Olde Daalhuis}, D.~W. Lozier, B.~I. Schneider,
  R.~F. Boisvert, C.~W. Clark, B.~R. Miller, B.~V. Saunders, H.~S. Cohl, and
  M.~A. McClain, eds.

\bibitem{Doslic2005}
T.~Do{\v{s}}li{\'c}.
\newblock Log-balanced combinatorial sequences.
\newblock {\em International Journal of Mathematics and Mathematical Sciences},
  2005(4):507--522, 2005.
\newblock \url{https://doi.org/10.1155/IJMMS.2005.507}.

\bibitem{Dubourdieu1940}
J.~Dubourdieu.
\newblock Sur un th\'eor\`eme de {M. S. Bernstein} relatif \`a la
  transformation de {Laplace--Stieltjes}.
\newblock {\em Compositio Mathematica}, 7:96--111, 1940.
\newblock \url{https://www.numdam.org/item/CM_1940__7__96_0/}.

\bibitem{DyachenkoKarp2022}
A.~Dyachenko and D.~Karp.
\newblock Integral representations of ratios of the {Gauss} hypergeometric
  functions with parameters shifted by integers.
\newblock {\em Mathematics}, 10(20), 2022.
\newblock Article 3903. \url{https://doi.org/10.3390/math10203903}.

\bibitem{Ferrari2018}
F.~Ferrari.
\newblock {Weyl} and {Marchaud} derivatives: a forgotten history.
\newblock {\em Mathematics}, 6(1), 2018.
\newblock Article 6. \url{https://doi.org/10.3390/math6010006}.

\bibitem{Hansen1988}
B.~G. Hansen.
\newblock On log-concave and log-convex infinitely divisible sequences and
  densities.
\newblock {\em The Annals of Probability}, 16(4):1832--1839, 1988.

\bibitem{Horn1967}
R.~A. Horn.
\newblock On infinitely divisible matrices, kernels, and functions.
\newblock {\em Zeitschrift f{\"u}r Wahrscheinlichkeitstheorie und Verwandte
  Gebiete}, 8:219--230, 1967.
\newblock \url{https://doi.org/10.1007/BF00531524}.

\bibitem{IsmailKelker1979}
M.~E.~H. Ismail and D.~H. Kelker.
\newblock Special functions, {Stieltjes} transforms and infinite divisibility.
\newblock {\em SIAM Journal on Mathematical Analysis}, 10(5):884--901, 1979.
\newblock \url{https://doi.org/10.1137/0510083}.

\bibitem{Kaluza1928}
T.~Kaluza.
\newblock {\"U}ber die koeffizienten reziproker potenzreihen.
\newblock {\em Mathematische Zeitschrift}, 28:161--170, 1928.
\newblock \url{https://doi.org/10.1007/BF01181155}.

\bibitem{KatrakhovSitnik1995}
V.~V. Katrakhov and S.~M. Sitnik.
\newblock Estimates of the {Jost} solution to a one-dimensional {Schr\"odinger}
  equation with a singular potential.
\newblock {\em Doklady Akademii Nauk}, 340(1):18--20, 1995.
\newblock In Russian; English translation: \emph{Doklady Mathematics} 51
  (1995), no. 1, 14--16. \url{https://www.mathnet.ru/eng/dan4585}.

\bibitem{Kustner2002}
R.~K{\"u}stner.
\newblock Mapping properties of hypergeometric functions and convolutions of
  starlike or convex functions of order {$\alpha$}.
\newblock {\em Computational Methods and Function Theory}, 2(2):597--610, 2002.
\newblock \url{https://doi.org/10.1007/BF03321867}.

\bibitem{MillerSamko2001}
K.~S. Miller and S.~G. Samko.
\newblock Completely monotonic functions.
\newblock {\em Integral Transforms and Special Functions}, 12(4):389--402,
  2001.

\bibitem{Olteanu2014}
O.~Olteanu.
\newblock On convexity and approximating the perimeter of an ellipse.
\newblock {\em Open Access Library Journal}, 1(1):1--7, 2014.
\newblock Article e332. \url{https://doi.org/10.4236/oalib.1100332}.

\bibitem{Podlubny1999}
I.~Podlubny.
\newblock {\em Fractional Differential Equations: An Introduction to Fractional
  Derivatives, Fractional Differential Equations, to Methods of Their Solution
  and Some of Their Applications}, volume 198 of {\em Mathematics in Science
  and Engineering}.
\newblock Academic Press, San Diego, CA, 1999.

\bibitem{RSS2007}
S.~Ruscheweyh, L.~Salinas, and T.~Sugawa.
\newblock Completely monotone sequences and universally prestarlike functions.
\newblock {\em Israel Journal of Mathematics}, 171(1):285--304, 2009.
\newblock \url{https://doi.org/10.1007/s11856-009-0050-9}. Author manuscript
  dated 9 March 2007 (Lemma 6.1):
  \url{https://www.cajpn.org/sugawa/papers/rss07.pdf}.

\bibitem{SamkoKilbasMarichev1993}
S.~G. Samko, A.~A. Kilbas, and O.~I. Marichev.
\newblock {\em Fractional Integrals and Derivatives: Theory and Applications}.
\newblock Gordon and Breach Science Publishers, Yverdon, 1993.

\bibitem{Segura2012}
J.~Segura.
\newblock On bounds for solutions of monotonic first order
  difference-differential systems.
\newblock {\em Journal of Inequalities and Applications}, 2012(1):65, 2012.
\newblock \url{https://doi.org/10.1186/1029-242X-2012-65}.

\bibitem{Segura2025}
J.~Segura.
\newblock On bounds for ratios of contiguous hypergeometric functions.
\newblock In H.~S. Cohl, R.~S. Costas-Santos, and R.~S. Maier, editors, {\em
  Classical Hypergeometric Functions and Generalizations}, volume 818 of {\em
  Contemporary Mathematics}, pages 71--93. American Mathematical Society, 2025.
\newblock \url{https://doi.org/10.1090/conm/818/16368}. Theorem numbering
  refers to arXiv:2408.05573v1 (2024),
  \url{https://arxiv.org/abs/2408.05573v1}.

\bibitem{ShishkinaSitnik2020}
E.~Shishkina and S.~Sitnik.
\newblock {\em Transmutations, Singular and Fractional Differential Equations
  with Applications to Mathematical Physics}.
\newblock Mathematics in Science and Engineering. Academic Press, London, 2020.
\newblock \url{https://doi.org/10.1016/C2019-0-00708-X}.

\bibitem{Sitnik2010}
S.~M. Sitnik.
\newblock Transmutations and applications: a survey.
\newblock arXiv:1012.3741v1, 2010.
\newblock 141 pp., in Russian. \url{https://arxiv.org/abs/1012.3741v1}.

\bibitem{Sitnik2017}
S.~M. Sitnik.
\newblock A short survey of {Buschman--Erd\'elyi} transmutations.
\newblock {\em Journal of Inequalities and Special Functions}, 8(1):140--157,
  2017.

\bibitem{Vojta2014}
V.~Vojta.
\newblock Fractional calculus and {Lambert} function {I}. {Liouville--Weyl}
  fractional integral.
\newblock {\em Acta Polytechnica}, 54(4):305--319, 2014.
\newblock \url{https://doi.org/10.14311/AP.2014.54.0305}.

\bibitem{Widder1946}
D.~V. Widder.
\newblock {\em The {Laplace} Transform}, volume~6 of {\em Princeton
  Mathematical Series}.
\newblock Princeton University Press, Princeton, NJ, 1946.
\newblock Second printing; first published in 1941.

\end{thebibliography}

\end{document}